\documentclass[reqno]{amsart}
\usepackage{amssymb, amsmath, amsthm, amscd, mathrsfs}

\usepackage{color}
\usepackage{paralist}
\usepackage{cite}
\usepackage{bigints}
\usepackage{dsfont}
\usepackage{empheq}
\usepackage{amssymb}
\usepackage{cases}
\usepackage{enumitem}
\allowdisplaybreaks

\usepackage{caption}
\usepackage{booktabs}

\usepackage{float}
\usepackage[ruled,vlined,linesnumbered,noresetcount]{algorithm2e}

\usepackage{hyperref}

\theoremstyle{plain}
\newtheorem{theorem}{Theorem}[section]
\newtheorem{lem}[theorem]{Lemma}
\newtheorem{cor}[theorem]{Corollary}
\newtheorem{prop}[theorem]{Proposition}

\newtheorem{rmk}{Remark}
\newtheorem{example}{Example}
\numberwithin{equation}{section}

\newcommand{\D}{\mathcal D}
\newcommand{\Lop}{\mathcal L}
\newcommand{\Rea}{\operatorname{Re}}
\newcommand{\ds}{\,\mathrm ds}
\newcommand{\norm}[1]{\left\lVert #1\right\rVert}
\newcommand{\ip}[2]{\left\langle #1,#2\right\rangle}

\def \d {\mathrm{d}}

\title[Gain-independent exponential stability of semigroups] 
      {Gain-independent exponential stability of contraction $C_0$-semigroups under nonnegative Miyadera--Voigt damping}

\author[S. E. Chorfi]{Salah-Eddine Chorfi$^{1}$}
\author[M. Ouzahra]{Mohamed Ouzahra$^{2}$
\NoCaseChange{%
\\\\
\normalfont\small
$^1$~Cadi Ayyad University, UCA, Faculty of Sciences Semlalia, Laboratory of Mathematics, Modeling and Automatic Systems, B.P. 2390, Marrakesh, Morocco\\
\texttt{s.chorfi@uca.ac.ma}\\
$^2$~Department of Mathematics \& Computer Science, Graduate Normal School, Sidi Mohamed Ben Abdellah University, Fez, Morocco\\
\texttt{mohamed.ouzahra@usmba.ac.ma}
}
}

\makeatletter 
\@namedef{subjclassname@2020}{%
  \textup{2020} Mathematics Subject Classification}
\makeatother


\begin{document}

\begin{abstract}
Let $A$ generate a contraction semigroup $(T(t))_{t\ge0}$ on a Hilbert space, and let $B\geq0$ be a self-adjoint operator with $\D(A)\subset \D(B)$. Under a finite-time $L^1$-admissibility assumption on $B$, we characterize the exponential stability of the semigroup generated by $A-\mu B$ on $\D(A)$ by a uniform lower bound on the sum of the energy dissipated by the free dynamics and the energy observed through $B^{\frac12}$ over a finite time interval. A quantitative comparison of the energy losses at two positive gains shows that exponential stability for one positive gain implies exponential stability for every positive gain. For an isometric free semigroup, the criterion reduces to exact observability through $B^{\frac12}$. Finally, the applications include a Neumann heat equation, a transport equation, and wave equations in one and several dimensions. These examples exhibit exponential stability for every positive gain even when the damping coefficient is unbounded. In the one-dimensional transport and wave equations, every nonzero nonnegative coefficient $b\in L^2(0,1)$ yields exponential stability for every positive gain, without any geometric condition on its support. In all four examples, the nonzero damping operators are finite-time but not infinite-time $L^1$-admissible.
\end{abstract}

\maketitle

\section{Introduction}

Let $A$ generate a $C_0$-semigroup $(T(t))_{t\ge0}$ on a Banach space $X$. Given an operator $B$ and a gain $\mu>0$, a recurring question in the asymptotic theory of linear evolution equations is whether the perturbed operator $A-\mu B$ generates an exponentially stable semigroup. When $B$ is bounded, the question is classical; see, e.g., \cite{LLR} for a skew-adjoint generator with compact resolvent. The situation changes completely when $B$ is unbounded, as in several applications: damping terms with singular coefficients, pointwise observation, and boundary feedback all produce perturbations that are unbounded on the state space. Two classes of unbounded perturbations are standard. A Miyadera--Voigt operator $B|_{\D(A)}\in\Lop(X_1,X)$, where $X_1=(\D(A),\norm{\cdot}_A)$, acts from $\D(A)$ into $X$, and the perturbed generator retains the domain $\D(A)$. A Desch--Schappacher operator acts on $X$ into the extrapolation space $X_{-1}$. Each class has its own admissibility condition, and in a reflexive space they are exchanged by duality. This paper focuses on the first class in a Hilbert space, with the specific structure where the unperturbed semigroup is contractive, and the perturbation is nonnegative and self-adjoint. In particular, the isometric case, corresponding to an internally damped conservative system, plays a distinguished role.

Exponential stability under Miyadera--Voigt perturbations was studied in Hilbert spaces in \cite{PZ}, where the unperturbed semigroup is assumed to be exponentially stable already, so that no observability condition is required. In reflexive Banach spaces, \cite{Ouz17} treats the same problem under a strong observability condition, with the unperturbed semigroup being contractive. The general Banach space theory for Miyadera--Voigt perturbations is developed in \cite{Ou}, where exponential stability for small gains is obtained under a weaker observation estimate. In our Hilbert space setting, this estimate reads
$$\int_0^\tau \norm{B^{\frac12}T(t)x}^2\,\mathrm{d}t \geq \delta \norm{T(\tau)x}^2,\; x\in\D(A),$$
for some $\tau,\delta>0$. Our exact observability (see \eqref{eq:observability}) implies this estimate, which in turn implies our generalized observability estimate (see \eqref{genobs}). Neither converse holds in general. Indeed, for $B=0$, the nilpotent left shift on $L^2(0,1)$ satisfies the final-state estimate at time $1$ but fails \eqref{eq:observability}, whereas $T(t)=e^{-t}I$ satisfies \eqref{genobs} but fails the final-state estimate at every positive time. If the free semigroup is isometric, all three estimates coincide. In this case, Corollary~\ref{cor:isometric} recovers exact observability from exponential stability under the finite-time admissibility assumption \eqref{eq:admissibility}.

We refer to \cite{Chill} for resolvent estimates of the generator in terms of observability properties. We also mention \cite{Amm1}, where the authors establish, under a suitable transfer-function boundedness condition, the equivalence between exponential stability of second-order evolution equations with unbounded feedback and exact observability of the associated conservative system, and derive nonuniform decay estimates from weaker observability estimates. The case of a bounded nonnegative damping was studied in \cite{Har89}. For second-order evolution equations with distributed delay, the recent paper \cite{BCE26} relates exponential stability to exact observability of the conservative system under a transfer-function bound and a domination condition on the delayed feedback.

For a class of abstract second-order systems with symmetric damping, Veseli\'c~\cite{Ves05} proved that exponential stability is preserved under positive rescaling of the damping. His approach uses a perturbation estimate for two contraction semigroups. In the present setting, Proposition~\ref{prop:gains} compares the energy lost by each initial state at two positive gains over the same prescribed time interval. The factor in \eqref{eq:E-comparison} is optimal as a function of the gain ratio (Remark~\ref{rmk3}).

A different line of work starts from an exponentially stable free semigroup and asks when stability survives a perturbation. In a Hilbert space, Gil'~\cite{Gil} gives a sufficient condition in terms of the commutator $[A,B]$, assumed to extend to a bounded operator, with $B$ possibly unbounded, through the Lyapunov operator $\displaystyle\int_0^\infty e^{tA^*}e^{tA}\d t$. In ordered Banach spaces, Gudoshnikov, Kamenskii and Nistri~\cite{GKN} characterize the exponential stability of the semigroup $e^{t(A+\mu B)}$, for a positive exponentially stable semigroup $e^{tA}$ and a positive bounded operator $B$, by the condition $\rho((-A)^{-1}\mu B)<1$, under compactness and analyticity assumptions. This shows that the stabilizing gains form the bounded interval $0<\mu<\frac{1}{\rho((-A)^{-1}B)}$ whenever $\rho((-A)^{-1}B)>0$. For analytic semigroups on reflexive Banach spaces, Singh, Cannarsa and Guglielmi~\cite{SCG} prove that exponential stability survives $\theta$-subordinate perturbations which are compact along the free flow, provided the perturbed semigroup is strongly stable, extending a theorem of Gibson. The preservation results above assume an exponentially stable
free semigroup. We allow a free semigroup that is not exponentially stable. The free semigroup is only assumed to be contractive. In the isometric case, to which most examples of Section~\ref{sec:expls} belong, it is not even strongly stable; the Lyapunov operator $\displaystyle\int_0^\infty T(t)^*T(t)\d t$ diverges; and our hypotheses impose no commutator condition. In Examples \ref{ex:neumann-heat-local-damping}-\ref{ex:dwave}, the free semigroup is not exponentially stable; damping produces exponential decay. The positivity in our work is that of $B$ as a quadratic form, $B\geq0$, which makes $-\mu B$ dissipative. It is unrelated to the order positivity of~\cite{GKN}, where the positive perturbation is destabilizing, which is why the gain is bounded there. Here, either every positive gain yields exponential stability, or none does (Theorem~\ref{thm:main}). Proposition~\ref{prop:compact} gives a complementary obstruction: on an infinite-dimensional Hilbert space, compact damping cannot exponentially stabilize an isometric semigroup.

Our main result, Theorem~\ref{thm:main}, characterizes exponential stability for general contraction semigroups under the finite-time
admissibility assumption \eqref{eq:admissibility}. The criterion \eqref{genobs} takes into account both the energy dissipated by the
free dynamics and the energy observed through $B^{\frac12}$. Proposition~\ref{prop:gains} compares the energy losses at two positive gains over the same time interval. This comparison shows that exponential stability is independent of the positive gain, although the decay rate may depend on it. When the free semigroup is isometric, its energy loss vanishes, and the criterion reduces to exact observability through $B^{\frac12}$ (Corollary~\ref{cor:isometric}). The Neumann heat equation shows why the free energy loss cannot, in general, be omitted.

In the applications, exponential stability for all positive gains can be decided from estimates on the unperturbed equation. The nonzero
damping operators satisfy the finite-time $L^1$-admissibility estimate \eqref{eq:admissibility}, although none
is infinite-time $L^1$-admissible for the free semigroup. For the Neumann heat equation (Example~\ref{ex:neumann-heat-local-damping}), exact observability fails, but a Poincaré-type inequality and the energy identity for the free equation yield the generalized observability estimate (see \eqref{genobs}). For periodic transport (Example~\ref{ex:transport}), integration along characteristics gives both admissibility and exact observability. For the string (Example~\ref{ex:wave}), a Fourier expansion over the time interval $(0,2)$ gives a complete characterization: among nonnegative coefficients $b\in L^2(0,1)$, exponential stability holds for every $\mu>0$ if and only if $\{b>0\}$ has positive measure. No geometric condition on this set is required. For the multidimensional wave equation (Example~\ref{ex:dwave}), a local energy estimate gives admissibility on $(0,\frac{1}{16})$, while a multiplier estimate gives exact observability for every observation time $\tau>2$.

The paper is organized as follows. Section~\ref{sec:gen} establishes generation for every positive gain and the
finite-time $L^2$-admissibility of $B^{\frac12}$. Section~\ref{sec:main} establishes the stability criterion for contraction semigroups and its specialization to isometric semigroups, examines the dependence of the decay rate on the gain, and discusses the role of the hypotheses. Section~\ref{sec:expls} is devoted to applications: heat, transport, and wave equations, with possibly unbounded singular damping coefficients. Finally, Section~\ref{sec:concl} collects the conclusions and some open questions.

\section{A generation theorem} \label{sec:gen}

Throughout the paper, $H$ is a (nontrivial) Hilbert space with inner product $\langle \cdot, \cdot\rangle$ and corresponding norm $\|\cdot\|$.

The following generation result requires no smallness condition on $\mu>0$. The generation assertion follows from \cite[Corollary~4.9]{PS} applied to the perturbation $-\mu B$, and contractivity follows from the dissipativity of $A-\mu B$. We include a direct proof for completeness.
\begin{theorem}
\label{thm0}
Let $A:\D(A)\subset H\to H$ generate a contraction $C_0$-semigroup $(T(t))_{t\geq0}$ on $H$. Let $B:\D(B)\subset H\to H$ be a nonnegative self-adjoint operator with $\D(A)\subset\D(B)$. Suppose that there exist $\tau_0>0$ and $K\geq0$ such that
\begin{equation}
  \int_0^{\tau_0}\norm{BT(t)x}\d t\leq K\norm{x},
  \; x\in\D(A).
  \label{eq:admissibility}
\end{equation}
Then, for every $\mu>0$, the operator
\[
  G_\mu=A-\mu B,\; \D(G_\mu)=\D(A),
\]
generates a contraction $C_0$-semigroup $(S_\mu(t))_{t\geq0}$ on $H$.
\end{theorem}

\begin{proof}
Because $B$ is closed and $\D(A)\subset\D(B)$, its restriction to $\D(A)$ is bounded for the graph norm $\norm{x}_A=\norm{x}+\norm{Ax}$. In particular, $BT(\cdot)x$ is continuous for $x\in\D(A)$.

Define the observation map initially on $\D(A)$ (see \cite{TW}) by
\[
  \Phi x:=BT(\cdot)x\in L^1(0,\tau_0;H).
\]
Assumption~\eqref{eq:admissibility} and the density of $\D(A)$ imply that $\Phi$ extends uniquely to a bounded operator still denoted $\Phi\colon H\to L^1(0,\tau_0;H)$, with $\norm{\Phi}\leq K$. Here, the closed unit ball $\overline{\mathbb{B}}_H$ of $H$ is weakly compact, and $\Phi$ is weak-to-weak continuous. Therefore, $\Phi \overline{\mathbb{B}}_H$ is weakly compact in $L^1(0,\tau_0;H)$.

Next, we use the Dunford--Pettis criterion, according to which a relatively weakly compact subset of a Bochner $L^1$-space is uniformly integrable; see \cite[Ch.4 \S2, Theorem 4]{DU} or \cite[Proposition 2.1]{PS}.
 Applied to $\Phi \overline{\mathbb{B}}_H$, it yields that
\[
 \lim_{\eta\downarrow0}\;
 \sup_{\substack{E\subset(0,\tau_0)\text{ measurable}\\ |E|\leq\eta}}
 \sup_{\norm{x}\leq1}\int_E\norm{(\Phi x)(t)}\d t=0.
\]
Consequently, the short-time admissibility constants satisfy
\begin{equation}
  k(h):=\sup_{\substack{x\in\D(A)\\\norm{x}\leq1}}
  \int_0^h\norm{BT(t)x}\d t\longrightarrow0
  \;\text{as }h\downarrow0.
  \label{eq:zero-class}
\end{equation}
Let us  fix $\mu>0$ and choose $h\in(0,\tau_0]$ sufficiently small such that $\mu k(h)<1$. Then
\[
  \int_0^h\norm{(-\mu B)T(t)x}\d t
  \leq\mu k(h)\norm{x},\; x\in\D(A).
\]
The Miyadera--Voigt perturbation theorem (e.g., \cite[Corollary III.3.16]{EN}) implies that $G_\mu=A-\mu B$ generates a $C_0$-semigroup $(S_\mu(t))_{t\geq0}$ on $H$.

Now, we prove an energy identity. Since $A$ generates a contraction $C_0$-semigroup,
\begin{equation} \label{eq:conservative}
\operatorname{Re}\langle A z, z\rangle \leq 0,\; z \in \mathcal{D}(A).
\end{equation}
Using $\dfrac{\mathrm{d}}{\mathrm{d} t}\|T(t) z\|^2=2 \operatorname{Re}\langle A T(t) z, T(t) z\rangle,\; z \in \mathcal{D}(A)$, equality holds in \eqref{eq:conservative} for every $z \in \mathcal{D}(A)$ if and only if $(T(t))_{t \geq 0}$ is isometric, in which case
\begin{equation}\label{eq:conservative:eq}
\operatorname{Re}\langle A z, z\rangle=0,\; z \in \mathcal{D}(A) .
\end{equation}
We encode the dissipation of $A$ in the Hermitian form defined, for $z, y \in$ $\mathcal{D}(A)$, by
\begin{equation}\label{forma}
\mathfrak{a}(z, y):=-\frac{1}{2}(\langle A z, y\rangle+\langle z, A y\rangle), \quad \mathfrak{a}(z):=\mathfrak{a}(z, z)=-\operatorname{Re}\langle A z, z\rangle \geq 0 .
\end{equation}
Being nonnegative, this form satisfies the Cauchy-Schwarz inequality $$|\mathfrak{a}(z, y)|^2 \leq \mathfrak{a}(z) \mathfrak{a}(y),$$ and it vanishes identically if and only if $(T(t))_{t \geq 0}$ is isometric.

For $x \in \mathcal{D}(A)$ and $\mu>0$, it follows that
$$
\frac{\mathrm{d}}{\mathrm{d} t}\left\|S_\mu(t) x\right\|^2=2 \operatorname{Re}\left\langle(A-\mu B) S_\mu(t) x, S_\mu(t) x\right\rangle=-2 \mathfrak{a}\left(S_\mu(t) x\right)-2 \mu\left\|B^{\frac{1}{2}} S_\mu(t) x\right\|^2 .
$$
The right-hand side is continuous in $t$. Indeed, $B$ is closed and defined on $\mathcal{D}\left(G_\mu\right)=$ $\mathcal{D}(A)$, hence bounded for the graph norm of the closed operator $G_\mu$, so that $B S_\mu(\cdot) x$ and $A S_\mu(\cdot) x=G_\mu S_\mu(\cdot) x+\mu B S_\mu(\cdot) x$ are continuous. Integration gives the energy identity
\begin{equation}\label{eq:energy}
\left\|S_\mu(t) x\right\|^2+2 \int_0^t \mathfrak{a}\left(S_\mu(s) x\right) \mathrm{d} s+2 \mu \int_0^t\left\|B^{\frac{1}{2}} S_\mu(s) x\right\|^2 \mathrm{d} s=\|x\|^2,\; t \geq 0,
\end{equation}
in which the term containing $\mathfrak{a}$ vanishes when $(T(t))_{t\ge 0}$ is isometric.

In particular, $\norm{S_\mu(t)x}\leq\norm{x}$ on the dense subspace $\D(A)$, and then on all of $H$. This proves the  contractivity of $(S_\mu(t))_{t\geq0}$.
\end{proof}

We then establish the finite-time $L^2$-admissibility of $B^\frac{1}{2}$.
\begin{lem}\label{lem:adm2}
Let $A$ and $B$ be as in Theorem~\ref{thm0} and assume \eqref{eq:admissibility}. Then,
for every $\tau>0$,
\begin{equation} \label{eq:adm2}
  \int_0^\tau \norm{B^{\frac{1}{2}}T(t)x}^2\d t\leq N_\tau K\norm{x}^2,
  \; x\in \D(A),
  \; N_\tau:=\left\lceil\frac\tau{\tau_0}\right\rceil.
\end{equation}
\end{lem}

\begin{proof}
Let $x\in\D(A)$ and $t\geq0$. Then $T(t)x\in \D(B^{\frac{1}{2}})$ and we have
\[
  \norm{B^{\frac{1}{2}}T(t)x}^2=\ip{BT(t)x}{T(t)x}
  \leq\norm{BT(t)x}\,\norm{T(t)x}\leq\norm{BT(t)x}\,\norm{x}.
\]
Integrating over $(0,\tau_0)$ and using \eqref{eq:admissibility} gives \eqref{eq:adm2} for $\tau=\tau_0$. For a general
$\tau>0$, write $N=N_\tau$, so that $\tau\leq N\tau_0$, and split so that
\begin{align*}
  \int_0^{N\tau_0}\norm{B^{\frac{1}{2}}T(t)x}^2\d t
  &=\sum_{j=0}^{N-1}\int_0^{\tau_0}\norm{B^{\frac{1}{2}}T(s)T(j\tau_0)x}^2\ds\\
  &\leq K\sum_{j=0}^{N-1}\norm{T(j\tau_0)x}^2\\
  &\leq NK\norm{x}^2.
\end{align*}
 \end{proof}

\section{Exponential stability of the perturbed semigroup}\label{sec:main}

\subsection{Characterization of exponential stability}

Let $\mu>0$ and recall that the $C_0$-semigroup $(S_\mu(t))_{t\ge 0}$ is exponentially stable if there exist constants $M_\mu \ge 1$ and $\sigma_\mu>0$ such that
\begin{equation}\label{expstab}
    \|S_\mu(t)\| \le M_\mu e^{-\sigma_\mu t} \quad \text{for all } t\ge 0.
\end{equation}

We first compare the energy lost over a fixed time interval at two gains. This comparison is valid for every contraction semigroup and will give the gain-independence in exponential stability.
\begin{prop}\label{prop:gains}
Let $A:\D(A)\subset H\to H$ generate a contraction $C_0$-semigroup $(T(t))_{t\geq0}$ on a Hilbert space $H$. Let $B:\D(B)\subset H\to H$ be a nonnegative self-adjoint operator with $\D(A)\subset\D(B)$. Suppose that \eqref{eq:admissibility} holds for some $\tau_0 >0$ and $K\ge 0$. Fix $\tau>0$, and set $E_\tau(\rho):=1-\norm{S_\rho(\tau)}^2\in[0,1]$ for $\rho>0$. Then, for every $x\in H$ and every $\mu,\nu>0$,
\begin{equation}\label{eq0:E-comparison}
  \norm{x}^2-\norm{S_\mu(\tau)x}^2\geq\min\Bigl\{\frac\mu\nu,\frac\nu\mu\Bigr\}\,\left(\norm{x}^2-\norm{S_\nu(\tau)x}^2\right).
\end{equation}
Consequently,
\begin{equation}\label{eq:E-comparison}
  E_\tau(\mu)\geq\min\Bigl\{\frac\mu\nu,\frac\nu\mu\Bigr\}\,E_\tau(\nu).
\end{equation}
Equivalently, $\mu\mapsto \frac{E_\tau(\mu)}{\mu}$ is nonincreasing and $\mu\mapsto\mu E_\tau(\mu)$ is nondecreasing on $(0,\infty)$.
\end{prop}

\begin{proof}
We use the form $\mathfrak{a}$ from \eqref{forma}. Fix $\tau>0$ and let $\mu,\nu>0$. For $x\in\D(A)$, set
\[
  u(t)=S_\nu(t)x,\; v(t)=S_\mu(t)x,\; w(t)=u(t)-v(t), \; t\ge 0.
\]
The difference solves
\[
  w'=Aw-\nu Bu+\mu Bv,\; w(0)=0.
\]
Taking the real part of its inner product with $w=u-v$, and expanding $\mathfrak{a}(w)=$ $\mathfrak{a}(u)+\mathfrak{a}(v)-2 \operatorname{Re} \mathfrak{a}(u, v)$, gives
$$
\begin{aligned}
\frac{1}{2} \frac{\mathrm{d}}{\mathrm{d} t}\|w\|^2= & -\mathfrak{a}(u)-\mathfrak{a}(v)+2 \operatorname{Re} \mathfrak{a}(u, v) \\
& -\nu\left\|B^{\frac{1}{2}} u\right\|^2-\mu\left\|B^{\frac{1}{2}} v\right\|^2+(\nu+\mu) \operatorname{Re}\left\langle B^{\frac{1}{2}} u, B^{\frac{1}{2}} v\right\rangle .
\end{aligned}
$$
We denote
$$
a_u=\int_0^\tau \mathfrak{a}(u(t)) \mathrm{d} t, \quad b_u=\int_0^\tau\left\|B^{\frac{1}{2}} u(t)\right\|^2 \mathrm{d} t,
$$
define $a_v$ and $b_v$ similarly, and set
$$
Q_u:=a_u+\nu b_u, \quad Q_v:=a_v+\mu b_v .
$$
By the energy identity \eqref{eq:energy}, written for $S_\nu$ and for $S_\mu$,
\begin{equation}\label{tag3.7}
2 Q_u=\|x\|^2-\left\|S_\nu(\tau) x\right\|^2, \quad 2 Q_v=\|x\|^2-\left\|S_\mu(\tau) x\right\|^2 .
\end{equation}
After integration over $(0, \tau)$, the Cauchy-Schwarz inequality, for the nonnegative form $\mathfrak{a}$ and in $L^2(0, \tau ; H)$, gives
$$
\begin{aligned}
\frac{1}{2}\|w(\tau)\|^2+Q_u+Q_v= & 2 \operatorname{Re} \int_0^\tau \mathfrak{a}(u(t), v(t)) \mathrm{d} t \\
& +(\nu+\mu) \operatorname{Re} \int_0^\tau\left\langle B^{\frac{1}{2}} u(t), B^{\frac{1}{2}} v(t)\right\rangle \mathrm{d} t \\
\leq & 2 \sqrt{a_u a_v}+(\nu+\mu) \sqrt{b_u b_v} .
\end{aligned}
$$
Let $\kappa:=\frac{\nu+\mu}{\sqrt{\nu \mu}} \geq 2$. By the Cauchy-Schwarz inequality in $\mathbb{R}^2$,
$$
2 \sqrt{a_u a_v}+(\nu+\mu) \sqrt{b_u b_v} \leq \kappa\left(\sqrt{a_u} \sqrt{a_v}+\sqrt{\nu b_u} \sqrt{\mu b_v}\right) \leq \kappa \sqrt{Q_u Q_v},
$$
and it follows that $Q_u+Q_v \leq \kappa \sqrt{Q_u Q_v}$. If $Q_v=0$, this forces $Q_u=0$. If $Q_v>0$, then $r:=\sqrt{\frac{Q_u}{Q_v}}$ satisfies $r^2-\kappa r+1 \leq$ 0 , that is, $(r-\sqrt{\frac\nu\mu})(r-\sqrt{\frac\mu\nu}) \leq 0$. Therefore
\begin{equation}\label{tag3.8}
Q_u \leq \max \left\{\frac{\mu}{\nu}, \frac{\nu}{\mu}\right\} Q_v, \quad \text { and then } \quad Q_v \geq \min \left\{\frac{\mu}{\nu}, \frac{\nu}{\mu}\right\} Q_u .
\end{equation}
By \eqref{tag3.7}, we obtain \eqref{eq0:E-comparison} for $x\in \D(A),$ and for every $x\in H$ by density.

For $\norm{x}=1$ the right-hand side of \eqref{eq0:E-comparison} is at least $\min\{\frac{\mu}{\nu},\frac{\nu}{\mu}\}E_\tau(\nu)$, and taking the infimum over the unit vectors of $\D(A)$, which are dense in the unit sphere, gives \eqref{eq:E-comparison}. For $\mu\geq\nu$, \eqref{eq:E-comparison} reads $\mu E_\tau(\mu)\geq\nu E_\tau(\nu)$, and with $\mu$ and $\nu$ exchanged it reads $\frac{E_\tau(\nu)}{\nu}\geq \frac{E_\tau(\mu)}{\mu}$; conversely, the two monotonicities give \eqref{eq:E-comparison} back.
\end{proof}

We now characterize exponential stability in terms of the free dynamics. For a contraction semigroup, the energy dissipated by
the free evolution and the energy observed through $B^{\frac12}$ both contribute to the criterion.

\begin{theorem}
\label{thm:main}
Let $A$ generate a contraction $C_0$-semigroup $(T(t))_{t\geq0}$ on a Hilbert space $H$. Let $B=B^*\geq0$ with
$\D(A)\subset\D(B)$, and assume the finite-time $L^1$-admissibility estimate \eqref{eq:admissibility}. For $\mu>0$, let $(S_\mu(t))_{t\geq0}$ be the contraction semigroup generated by $A-\mu B$ on $\D(A)$.

Then the following assertions are equivalent:
\begin{enumerate}
\item[\textup{(i)}] There exist $\tau,\delta>0$ such that
\begin{equation}\label{genobs}
  \norm{x}^2-\norm{T(\tau)x}^2
  +\int_0^\tau\norm{B^{\frac12}T(t)x}^2\,\mathrm{d}t
  \geq\delta\norm{x}^2,
  \; x\in\D(A).
\end{equation}
\item[\textup{(ii)}] $(S_\mu(t))_{t\geq0}$ is exponentially stable for some $\mu>0$.
\item[\textup{(iii)}] $(S_\mu(t))_{t\geq0}$ is exponentially stable for every $\mu>0$.
\end{enumerate}
\end{theorem}

\begin{proof}
Fix $\tau,\mu>0$ and $x\in\D(A)$. Set
\[
  u(t)=T(t)x,\qquad v(t)=S_\mu(t)x,\qquad w(t)=u(t)-v(t).
\]
For $z=u,v,w$, write
\[
  I_z=\int_0^\tau\mathfrak a(z(t))\,\mathrm{d}t,\qquad
  \mathcal{O}_z=\int_0^\tau\norm{B^{\frac12}z(t)}^2\,\mathrm{d}t,
\]
where $\mathfrak a(y)=-\Rea\ip{Ay}{y}$ for $y\in\D(A)$.
The free and damped energy identities give
\[
  d_0:=\norm{x}^2-\norm{u(\tau)}^2=2I_u,\qquad
  d_\mu:=\norm{x}^2-\norm{v(\tau)}^2=2I_v+2\mu \mathcal{O}_v.
\]

\smallskip
\noindent\emph{\textup{(ii)} $\Longrightarrow$ \textup{(i)}.}
Since $w'=Aw+\mu Bv$ and $w(0)=0$, we have
\[
  2\mu\Rea\int_0^\tau\ip{Bv(t)}{w(t)}\,\mathrm{d}t
  =\norm{w(\tau)}^2+2I_w.
\]
Expanding $\mathcal{O}_u$ with $u=v+w$ therefore yields
\begin{equation}\label{eq:free-damped-balance}
  \mu \mathcal{O}_u=\mu \mathcal{O}_v+\mu \mathcal{O}_w+\norm{w(\tau)}^2+2I_w.
\end{equation}
Since $v=u-w$, the Cauchy--Schwarz inequality for the nonnegative
form $\mathfrak a$ gives $I_v\leq 2I_u+2I_w$. Consequently,
\begin{equation}\label{eq:loss-upper}
  d_\mu\leq 4I_u+4I_w+2\mu \mathcal{O}_v
  \leq 2d_0+2\mu \mathcal{O}_u
  \leq 2\max\{1,\mu\}(d_0+\mathcal{O}_u).
\end{equation}
If $S_\mu$ is exponentially stable, choose $\tau>0$ such that
$q:=\norm{S_\mu(\tau)}<1$. Then $d_\mu\geq(1-q^2)\norm{x}^2$,
so \eqref{genobs} holds with $\delta=\frac{1-q^2}{2\max\{1,\mu\}}$.

\smallskip
\noindent\emph{\textup{(i)} $\Longrightarrow$ \textup{(ii)}.}
Let $\tau,\delta>0$ be as in \eqref{genobs} and set
$L=\lceil\frac\tau{\tau_0}\rceil K$. Splitting $[0,\tau]$ into intervals of
length at most $\tau_0$, we obtain from \eqref{eq:admissibility}
and the contractivity of $T$ that
\[
  \int_0^\tau\norm{Bu(t)}\,\mathrm{d}t\leq L\norm{x}.
\]
Writing the equation for $w$ in the form $w'=(A-\mu B)w+\mu Bu$
and using the contractivity of $S_\mu$, we find
\begin{equation}\label{eq:free-forcing}
  w(t)=\mu\int_0^t S_\mu(t-s)Bu(s)\,\mathrm{d}s,\qquad
  \norm{w(t)}\leq\mu\int_0^t\norm{Bu(s)}\,\mathrm{d}s .
\end{equation}
In particular,
\[
  d_0-d_\mu=\norm{v(\tau)}^2-\norm{u(\tau)}^2
  \leq 2\norm{x}\,\norm{w(\tau)}\leq 2\mu L\norm{x}^2 .
\]
Expanding $\mathcal{O}_v$ with $v=u-w$ and applying \eqref{eq:free-forcing}
with $g(t)=\norm{Bu(t)}$, we also obtain
\begin{align}
 \mathcal{O}_u-\mathcal{O}_v
 &=2\Rea\int_0^\tau\ip{Bu(t)}{w(t)}\,\mathrm{d}t-\mathcal{O}_w \notag\\
 &\leq 2\mu\int_0^\tau g(t)\int_0^t g(s)\,\mathrm{d}s\,\mathrm{d}t
 =\mu\left(\int_0^\tau g(t)\,\mathrm{d}t\right)^2
 \leq \mu L^2\norm{x}^2. \label{eq:obs-difference}
\end{align}
Since $2\mu \mathcal{O}_v\leq d_\mu$, it follows that
\[
  \delta\norm{x}^2\leq d_0+\mathcal{O}_u
  \leq \left(1+\frac{1}{2\mu}\right)d_\mu
     +\mu L(2+L)\norm{x}^2 .
\]
Thus, for every $\mu>0$,
\begin{equation}\label{eq:loss-lower}
  d_\mu\geq
  \frac{2\mu}{1+2\mu}\bigl(\delta-\mu L(2+L)\bigr)\norm{x}^2 .
\end{equation}
For all sufficiently small $\mu>0$, the coefficient on the right is positive. By density, $\norm{S_\mu(\tau)}<1$. The semigroup
property and contractivity then imply exponential stability.

\smallskip
\noindent\emph{\textup{(ii)} $\Longrightarrow$ \textup{(iii)}.}
If $S_\nu$ is exponentially stable for some $\nu>0$, choose $\tau>0$
such that $E_\tau(\nu)=1-\norm{S_\nu(\tau)}^2>0$.
By Proposition~\ref{prop:gains}, for every $\mu>0$,
\[
  E_\tau(\mu)\geq
  \min\left\{\frac{\mu}{\nu},\frac{\nu}{\mu}\right\}E_\tau(\nu)>0.
\]
Hence $\norm{S_\mu(\tau)}<1$, and $S_\mu$ is exponentially stable.
The implication \textup{(iii)} $\Longrightarrow$ \textup{(ii)} is immediate.
\end{proof}

Recall that the free dynamics is exactly observable through $B^{\frac{1}{2}}$ if there exist $\tau,\delta>0$ such that
\begin{equation}\label{eq:observability}
  \int_0^\tau\norm{B^{\frac12}T(t)x}^2\,\mathrm{d}t
  \geq\delta\norm{x}^2,\; x\in\D(A).
\end{equation}
Since $T$ is contractive, \eqref{eq:observability} implies \eqref{genobs} and hence exponential stability for every $\mu>0$. For an isometric semigroup the converse also holds.

\begin{cor}[Isometric semigroups]\label{cor:isometric}
Under the assumptions of Theorem~\ref{thm:main}, suppose in addition that $(T(t))_{t\geq0}$ is isometric.
Then the following assertions are equivalent:
\begin{enumerate}
\item[\textup{(i)}] The free dynamics is exactly observable through $B^{\frac12}$, i.e., \eqref{eq:observability} holds for
some $\tau,\delta>0$.
\item[\textup{(ii)}] $(S_\mu(t))_{t\geq0}$ is exponentially stable for some $\mu>0$.
\item[\textup{(iii)}] $(S_\mu(t))_{t\geq0}$ is exponentially stable for every $\mu>0$.
\end{enumerate}
Moreover, if $\norm{S_\mu(\tau)}\leq q<1$, then \eqref{eq:observability} holds at the same time $\tau$
with $\delta=\frac{1-q^2}{2\mu}$.
\end{cor}

\begin{proof}
Since $\norm{T(\tau)x}=\norm{x}$, condition \eqref{genobs} reduces to \eqref{eq:observability}. The equivalence follows
from Theorem~\ref{thm:main}.

For the quantitative assertion, $\mathfrak a$ vanishes identically. In the notation of the preceding proof,
\eqref{eq:free-damped-balance} becomes
\begin{equation}\label{eq:isometric-balance}
  \mathcal{O}_u=\mathcal{O}_v+\mathcal{O}_w+\frac{1}{\mu}\norm{w(\tau)}^2.
\end{equation}
Hence \[
  \mathcal{O}_u\geq \mathcal{O}_v
  =\frac{d_\mu}{2\mu}
  \geq\frac{1-q^2}{2\mu}\norm{x}^2.
\]
\end{proof}

The proof of Theorem~\ref{thm:main} also identifies the times at which the damped semigroup is strictly contractive.
\begin{cor}[Dichotomy at a prescribed time]\label{cor:dicho}
Under the assumptions of Theorem~\ref{thm:main}, fix $\tau>0$. Exactly one of the following alternatives holds:
\begin{enumerate}
\item[\textup{(a)}] Estimate \eqref{genobs} holds at time $\tau$ for some $\delta>0$, and $\norm{S_\mu(\tau)}<1$ for every $\mu>0$.
\item[\textup{(b)}] Estimate \eqref{genobs} fails at time $\tau$ for every $\delta>0$, and $\norm{S_\mu(\tau)}=1$ for every $\mu>0$.
\end{enumerate}
\end{cor}

\begin{proof}
If \eqref{genobs} holds at time $\tau$, then \eqref{eq:loss-lower} gives $\norm{S_\nu(\tau)}<1$ for some $\nu>0$. By
\eqref{eq:E-comparison}, the same holds for every $\mu>0$. Conversely, if $\norm{S_\mu(\tau)}<1$ for some $\mu>0$, then \eqref{eq:loss-upper} gives \eqref{genobs} at that same time. The conclusion follows by contractivity.
\end{proof}
\begin{rmk}
If $T$ is exponentially stable, one can choose $\tau>0$ such that $\norm{T(\tau)}<1$. Then the free energy loss alone gives
\eqref{genobs} with $\delta=1-\norm{T(\tau)}^2$. Thus every damping operator satisfying the hypotheses of Theorem~\ref{thm:main}
preserves exponential stability for every positive gain.
\end{rmk}

\begin{cor}[Infinite-time admissibility and exponential stability]
\label{cor:infinite-admissibility}
Let $A$ and $B$ satisfy the assumptions of Theorem~\ref{thm:main}, and assume that the generalized observability estimate \eqref{genobs} holds. Then the following assertions are equivalent:
\begin{enumerate}
    \item[\textup{(i)}] $B$ is infinite-time $L^1$-admissible for
    $(T(t))_{t\geq0}$, that is, there exists $\gamma>0$ such that
    \begin{equation}\label{eq:infinite-admissibility}
        \int_0^\infty \norm{BT(t)x}\,\d t
        \leq \gamma\norm{x},
        \; x\in\D(A).
    \end{equation}
    \item[\textup{(ii)}] $(T(t))_{t\geq0}$ is exponentially stable.
\end{enumerate}
In particular, if $(T(t))_{t\geq0}$ is isometric, exact observability through $B^{\frac12}$ precludes infinite-time $L^1$-admissibility of $B$.
\end{cor}

\begin{proof}
$\textup{(i)}\Longrightarrow \textup{(ii)}$. Let $\tau,\delta>0$ be as in \eqref{genobs}, and fix $x\in\D(A)$. Since $T(t)\D(A)\subset\D(A)$ for every $t\geq0$,
applying \eqref{genobs} to $T(k\tau)x$ gives
\begin{align*}
    \delta\norm{T(k\tau)x}^2
    &\leq \norm{T(k\tau)x}^2-\norm{T((k+1)\tau)x}^2\\
    &\quad+\int_{k\tau}^{(k+1)\tau}
    \norm{B^{\frac12}T(t)x}^2\,\d t.
\end{align*}
Summing over $k=0,\ldots,n-1$, we obtain
\begin{equation*}
    \delta\sum_{k=0}^{n-1}\norm{T(k\tau)x}^2
    \leq \norm{x}^2-\norm{T(n\tau)x}^2
    +\int_0^{n\tau}\norm{B^{\frac12}T(t)x}^2\,\d t.
\end{equation*}
By contractivity and \eqref{eq:infinite-admissibility},
\begin{align*}
    \int_0^{n\tau}\norm{B^{\frac12}T(t)x}^2\,\d t
    &=\int_0^{n\tau}\ip{BT(t)x}{T(t)x}\,\d t\\
    &\leq \norm{x}\int_0^{n\tau}\norm{BT(t)x}\,\d t\\
    &\leq \gamma\norm{x}^2.
\end{align*}
Moreover, since $t\mapsto\norm{T(t)x}$ is nonincreasing,
\[
    \sum_{k=0}^{n-1}\norm{T(k\tau)x}^2
    \geq n\norm{T(n\tau)x}^2.
\]
Combining these estimates yields
\[
    (1+n\delta)\norm{T(n\tau)x}^2
    \leq (1+\gamma)\norm{x}^2.
\]
Hence, by density,
\[
    \norm{T(n\tau)}^2
    \leq \frac{1+\gamma}{1+n\delta}<1
    \qquad\text{whenever } n>\frac{\gamma}{\delta}.
\]
The semigroup property then implies exponential stability.

\medskip
\noindent
$\textup{(ii)}\Longrightarrow \textup{(i)}$. Suppose that $\norm{T(t)}\leq Me^{-\omega t}$ for some $M\geq1$ and $\omega>0$. By the semigroup property
and \eqref{eq:admissibility}, for every $x\in\D(A)$,
\begin{align*}
    \int_0^\infty\norm{BT(t)x}\,\d t
    &=\sum_{k=0}^\infty\int_0^{\tau_0}
    \norm{BT(s)T(k\tau_0)x}\,\d s\\
    &\leq K\sum_{k=0}^\infty\norm{T(k\tau_0)x}\\
    &\leq KM\sum_{k=0}^\infty e^{-k\omega\tau_0}\norm{x}\\
    &=\frac{KM}{1-e^{-\omega\tau_0}}\norm{x}.
\end{align*}
This proves \eqref{eq:infinite-admissibility}.

Finally, if $(T(t))_{t\geq0}$ is isometric, then \eqref{genobs} reduces to \eqref{eq:observability}, and the conclusion follows from the fact that an isometric semigroup on a nontrivial Hilbert space cannot be exponentially stable.
\end{proof}

Since none of the unperturbed semigroups considered in Section~\ref{sec:expls} is exponentially stable, Corollary~\ref{cor:infinite-admissibility} shows that the nonzero damping operators in all four examples are finite-time but not infinite-time $L^1$-admissible. Thus, the finite-time nature of the admissibility assumption is essential for these applications.

\subsection{The decay rate as a function of the gain}
Replacing $B$ by $\mu B$ multiplies the observation term in
\eqref{genobs} by $\mu$ and leaves the free energy loss unchanged.
Thus the validity of \eqref{genobs} is independent of the positive
gain. The quantitative comparison \eqref{eq:E-comparison} is stronger:
it relates the energy losses of the damped semigroups at two gains
over the same time interval. We first examine the decay rate for
small gains.

\begin{cor}[Decay rate for small gains]\label{cor:smallgain}
Under the assumptions of Theorem~\ref{thm:main}, suppose that
\eqref{genobs} holds with constants $\tau,\delta>0$.
Set $L=\lceil\frac{\tau}{\tau_0}\rceil K$ and, for sufficiently small
$\mu>0$, define
\begin{equation}\label{eq:small-gain}
  q_\mu=\left(1-\frac{2\mu}{1+2\mu}
                  \bigl(\delta-\mu L(2+L)\bigr)\right)^{\frac12}.
\end{equation}
Then $0<q_\mu<1$ and
\[
  \norm{S_\mu(t)}\leq M_\mu e^{-\sigma_\mu t},\qquad t\geq0,
  \qquad M_\mu=q_\mu^{-1},\qquad
  \sigma_\mu=-\frac{\ln q_\mu^2}{2\tau}.
\]
Moreover, as $\mu\downarrow0$,
\begin{equation}\label{eq:small-gain-rate}
  \ln M_\mu=\mu\delta+O(\mu^2),\qquad
  \sigma_\mu=\frac{\mu\delta}{\tau}+O(\mu^2).
\end{equation}
\end{cor}

\begin{proof}
By \eqref{eq:loss-lower} and density,
$\norm{S_\mu(\tau)}\leq q_\mu$. Since
$q_\mu^2=1-2\mu\delta+O(\mu^2)$, we have $0<q_\mu<1$ for all
sufficiently small $\mu>0$. Writing $t=n\tau+r$ with
$n\in\mathbb N_0$ and $0\leq r<\tau$, we obtain
\[
  \norm{S_\mu(t)}\leq q_\mu^n
  \leq q_\mu^{-1}\exp\left(\frac{t}{\tau}\ln q_\mu\right).
\]
The expansions follow from $\ln q_\mu^2=-2\mu\delta+O(\mu^2)$.
\end{proof}

\begin{rmk}[The small-gain estimate]\label{rmk:charobs}
The exponent in \eqref{eq:small-gain-rate} is a guaranteed decay rate. It need not be the optimal one. If \eqref{eq:observability} holds with the same $\tau$ and $\delta$, then $\mathcal{O}_v\geq \mathcal{O}_u-\mu L^2\norm{x}^2$ and $d_\mu\geq 2\mu \mathcal{O}_v$ give the sharper bound
\[
  \norm{S_\mu(\tau)}^2\leq 1-2\mu\delta+2\mu^2L^2.
\]
Both bounds yield the same first-order term $\frac{\mu\delta}\tau$ for the guaranteed decay rate as $\mu\downarrow0$.
\end{rmk}

\begin{rmk}[Independence of the gain and the large-gain regime]\label{rmk:rate}
Proposition~\ref{prop:gains} quantifies the implication \textup{(ii)} $\Longrightarrow$ \textup{(iii)} in Theorem~\ref{thm:main}.
Fix $\tau,\nu>0$ such that $E_\tau(\nu)>0$. For every $\mu>\nu$, \eqref{eq:E-comparison} gives
\[
  E_\tau(\mu)\geq\frac{\nu}{\mu}E_\tau(\nu)=:\eta_\mu\in(0,1).
\]
The semigroup property therefore yields
\[
  \norm{S_\mu(t)}
  \leq (1-\eta_\mu)^{-\frac12}e^{-\sigma_\mu t},\qquad
  \sigma_\mu=-\frac{\ln(1-\eta_\mu)}{2\tau}
  \geq\frac{\nu E_\tau(\nu)}{2\tau\mu}.
\]
This lower bound is of order $\frac1\mu$ as $\mu\to\infty$. The next remark shows that this order is attained by the uniformly
damped string, whereas the optimal decay rate for periodic transport grows linearly with the gain.
\end{rmk}

\begin{rmk}[Sharpness of the dependence on the gain]\label{rmk3}
Set the optimal exponent
$$\gamma_*(\mu)=\sup \left\{\gamma \geq 0: \exists M\ge 1,\left\|S_\mu(t)\right\| \leq M e^{-\gamma t}\; \forall t \geq 0\right\}.$$

In Example \ref{ex:transport}, if $\beta>0$, then $S_\rho(1)=e^{-\rho\beta}I$, so that $E_1(\rho)=1-e^{-2\rho\beta}\sim 2\beta\rho$ as $\rho\downarrow0$.

For the Dirichlet wave equation of Example \ref{ex:wave} with $b\equiv1$, the result of Cox and Zuazua \cite[Theorem~2.1]{CZ94} gives
\[
  \gamma_*(\mu)
  = \frac{\mu-\sqrt{\mu^2-4\pi^2}}{2}
  \qquad (\mu>2\pi).
\]
In particular, $\mu\gamma_*(\mu)\to\pi^2$ as $\mu\to\infty$.

For the large-gain regime, fix $\nu,\tau>0$ such that $E_\tau(\nu)>0$. Indeed, at $\tau=2$ the Fourier identity for the string with $b\equiv1$ gives \eqref{eq:observability}. By Corollary~\ref{cor:dicho}, $E_2(\nu)>0$ for every $\nu>0$. For $\mu\ge2\pi$, the vector $(\sin(\pi x),\lambda_\mu\sin(\pi x))$ is an eigenvector of $A-\mu B$, where
\[
 \lambda_\mu=-\frac{2\pi^2}{\mu+\sqrt{\mu^2-4\pi^2}}
       \ \in \left[-\frac{2 \pi^2}{\mu},-\frac{\pi^2}{\mu}\right].
\]
Consequently $\|S_\mu(\tau)\|\ge e^{\lambda_\mu\tau}$. Together with \eqref{eq:E-comparison}, this gives, for $\mu\ge\max\{\nu,2\pi\}$,
\[
  \frac{\nu E_\tau(\nu)}{\mu}
   \le E_\tau(\mu)
   \le 1-e^{2\lambda_\mu\tau}
   \le \frac{4\pi^2\tau}{\mu}.
\]
In fact, $\mu E_\tau(\mu)$ is nondecreasing by Proposition \ref{prop:gains}; the last inequality shows that it tends to a finite limit $L_\tau>0$. For each fixed $r>1$, the wave example therefore gives
\[
  \lim_{\rho\to\infty}\frac{E_\tau(r\rho)}{E_\tau(\rho)}=\frac1r .
\]
For $0<r<1$, the transport example gives the limit
$\dfrac{E_1(r\rho)}{E_1(\rho)}\to r$ as $\rho\downarrow0$. Hence the factor
$\min\{r,\frac1r\}$ in \eqref{eq:E-comparison} cannot be increased as a universal function of the
ratio $r=\frac\mu\nu$.
\end{rmk}

\begin{rmk}[conserved subspace and strong stability]\label{rmk4}
The pointwise inequality \eqref{eq0:E-comparison} carries more than exponential stability. First, the closed subspace
$$\mathcal{N}_\mu:=\left\{x \in H:\left\|S_\mu(t)x\right\|=\|x\| \text{ for all }t \geq 0\right\}$$
does not depend on $\mu>0$. Second, strong stability is independent of the gain as well. Indeed, let $S_\nu$ be strongly stable, let $\mu>0$, $c:=\min \{\frac\mu\nu, \frac\nu\mu\} \in(0,1]$, and set $\ell_\mu(x):=\lim \limits_{t \rightarrow \infty}\left\|S_\mu(t) x\right\|^2$, which exists by contractivity. Letting $\tau \rightarrow \infty$ in \eqref{eq0:E-comparison} gives $\ell_\mu(y) \leq(1-c)\|y\|^2$ for every $y \in H$. Applied to $y=S_\mu(s) x$, for which $\ell_\mu(y)=\ell_\mu(x)$, and letting $s \rightarrow \infty$, this gives $\ell_\mu(x) \leq(1-c) \ell_\mu(x)$, that is, $\ell_\mu(x)=0$.
\end{rmk}

\subsection{Sharpness of the hypotheses}

The dichotomy is already decisive for a whole class of damping operators, for which the observability estimate \eqref{eq:observability} can never hold.

The next result concerns compact damping.
\begin{prop}\label{prop:compact}
Under the assumptions of Theorem~\ref{thm:main}, suppose that $\dim H=\infty$ and $B\in \mathcal{K}(H)$ is compact. Then the observability estimate \eqref{eq:observability} fails. If, moreover, $(T(t))_{t\ge0}$ is isometric, then $(S_\mu(t))_{t\ge0}$ is exponentially stable for no $\mu>0$.
\end{prop}

\begin{proof}
$B^{\frac{1}{2}}$ is compact as well, and \eqref{eq:observability} extends to every $x\in H$ by Lemma~\ref{lem:adm2}. Let $(e_n)_{n\ge1}$ be an orthonormal sequence. For each $t$ we have $T(t)e_n\rightharpoonup0$, hence $\norm{B^{\frac{1}{2}}T(t)e_n}\to0$ by compactness, while $\norm{B^{\frac{1}{2}}T(t)e_n}\leq\norm{B^{\frac{1}{2}}}$ by contractivity; dominated convergence gives $\displaystyle\int_0^\tau\norm{B^{\frac{1}{2}}T(t)e_n}^2\d t\to0$, which contradicts \eqref{eq:observability}. The last assertion follows from Corollary~\ref{cor:isometric}.
\end{proof}

\begin{rmk}[compact perturbations]\label{rmk:guo}
The last assertion of Proposition~\ref{prop:compact} can also be obtained from the invariance of the essential growth bound under compact perturbations \cite[Lemma~1]{Guo}. If $B$ is compact, then $T(t)-S_\mu(t)=\mu\displaystyle\int_0^tT(t-s)BS_\mu(s)\ds$ is compact, as in the proof of \cite[Corollary~1]{Guo}, so that $S_\mu$ and $T$ have the same essential growth bound; and, in the isometric case, the latter vanishes, since an isometry of an infinite-dimensional space preserves the measure of noncompactness of bounded sets and thus has essential spectral radius $1$. Hence $\omega_0(S_\mu)\geq0$. This argument works in Banach spaces and uses neither the self-adjointness nor the nonnegativity of $B$; the proof above gives more in the present setting, namely the failure of \eqref{eq:observability} itself. The nonstabilization assertion is a special case of \cite[Theorem 1]{Guo2} (see \cite{GGZ07}) for reflexive Banach spaces, which does not require positivity and extends a result of Triggiani \cite{Trig}. The proof above identifies the obstruction in our setting: compact damping prevents \eqref{eq:observability}, even when the free semigroup is only contractive. A related result of Gibson~\cite{Gib} states that a compact perturbation of the generator of an exponentially stable $C_0$-semigroup on a Hilbert space preserves exponential stability, provided that the perturbed semigroup is both contractive and strongly stable. For an extension to a class of relatively bounded perturbations of generators of analytic semigroups, see~\cite{SCG}.
\end{rmk}
The isometry of the free semigroup allows us to omit the free energy loss in \eqref{genobs}. Self-adjointness of $B$ plays a different
role: the comparison of energy losses at two gains can fail for an accretive operator, even in dimension two.

\begin{rmk}[the role of isometry]\label{rmk:scope}
For a general contraction semigroup, exponential stability need not imply \eqref{eq:observability}. Indeed, take $A=-I$ and $B=0$ on
a nontrivial Hilbert space. Then $S_\mu(t)=T(t)=e^{-t}I$ for every $\mu>0$. Estimate \eqref{genobs} holds for every $\tau>0$ with
$\delta=1-e^{-2\tau}$, whereas \eqref{eq:observability} fails.
\end{rmk}

The next result shows that accretivity alone does not suffice for gain independence.
\begin{prop}\label{prop:selfadj}
Let $H=\mathbb C^2$, let $A=J:=\left(\begin{matrix}0&1\\-1&0\end{matrix}\right)$, which generates the rotation group, and let $B:=J+P$ with $P:=\left(\begin{matrix}1&0\\0&0\end{matrix}\right)$. Then $B$ is accretive, $\Rea\ip{Bz}{z}=|z_1|^2\geq0$, the analogue of \eqref{eq:observability} holds,
\[
  \int_0^\pi\Rea\ip{BT(t)x}{T(t)x}\d t=\frac\pi2\norm{x}^2,\qquad x\in H,
\]
and $S_\mu$ is exponentially stable for every $\mu\in(0,\infty)\setminus\{1\}$, but not for $\mu=1$.
\end{prop}

\begin{proof}
Since $\Rea\ip{Jz}{z}=0$, we have $\Rea\ip{Bz}{z}=\ip{Pz}{z}=|z_1|^2$. As $(T(t)x)_1=x_1\cos t+x_2\sin t$ and $\displaystyle\int_0^\pi\cos t\sin t\,\d t=0$, the integral equals $\frac\pi2(|x_1|^2+|x_2|^2)$. Finally, $A-\mu B=(1-\mu)J-\mu P$. For $\mu=1,$ this is $-P$, which has the eigenvalue $0$, so that $S_1$ is not exponentially stable. For $\mu\neq1,$ its trace $-\mu$ is negative, and its determinant $(1-\mu)^2$ is positive, so that both eigenvalues lie in the open left half-plane and $S_\mu$ is exponentially stable.
\end{proof}

The identity $\ip{Bv}{w}=\ip{B^{\frac12}v}{B^{\frac12}w}$ is used both in the proof of Proposition~\ref{prop:gains} and in the comparison
of the free and damped observations in Theorem~\ref{thm:main}. In the example, the skew part of $B$ alters the conservative dynamics, from $J$ to $(1-\mu)J$, and the observability of the effective free dynamics depends on $\mu$.

\section{Applications}\label{sec:expls}
In this section, we apply our main results to some examples of internally damped heat, transport and wave equations. In Example~\ref{ex:neumann-heat-local-damping}, the free Neumann heat semigroup is contractive but not isometric. The generalized estimate \eqref{genobs} yields exponential stability under unbounded damping, although exact observability through $B^{\frac12}$ fails. For periodic transport, the characteristic formula gives an optimal exponential decay rate of the semigroup (Example~\ref{ex:transport}). For the one-dimensional wave equation with $0\leq b\in L^2(0,1)$, exponential stability holds for every $\mu>0$ if and only if $\{b>0\}$ has positive measure (Example~\ref{ex:wave}). Finally, Example~\ref{ex:dwave} treats the wave equation on the unit ball in dimension $d\geq 3$, with damping localized in a boundary layer and singular at an interior point.

In Examples~\ref{ex:neumann-heat-local-damping}--\ref{ex:wave}, the damping coefficient may
be any nonnegative $b\in L^2(0,1)$. For every $\mu>0$, exponential stability holds if and only if $b\not\equiv0$. This class includes, for instance, measurable coefficients satisfying
\[
 0\le b(x)\le M\left(1+\sum_{j=1}^m |x-x_j|^{-\alpha_j}\right)
 \;\text{for a.e. }x\in(0,1),
 \; x_j\in[0,1],\; 0<\alpha_j<\tfrac12 ,
\]
for some \(M>0\). The exponent \(\frac14\) in the explicit examples is chosen for convenience. In Example~\ref{ex:dwave}, a local energy estimate allows a similar upper bound near an interior point, while a positive lower bound on a boundary layer yields observability.

We start with an application where the semigroup is a contraction that is not an isometry.
\begin{example}[Neumann heat equation]
\label{ex:neumann-heat-local-damping}
Let \(H=L^2(0,1)\) and consider the heat equation
\[
 \begin{cases}
  \partial_t u-\partial_x^2u+\mu b(x)u=0,
       & t>0,\quad 0<x<1,\\
  \partial_xu(t,0)=\partial_xu(t,1)=0, & t>0,\\
  u(0,x)=f(x), & 0<x<1,
 \end{cases}
\]
where the damping coefficient satisfies $0\leq b\in L^2(0,1)$ and $b\not\equiv0.$

In particular, this assumption allows for unbounded coefficients satisfying $b(x)=O(x^{-\alpha})$ as $x\to0^+$, with $0<\alpha<\frac12$, provided that $b\in L^\infty(\varepsilon,1)$ for every $0<\varepsilon<1.$ 

Since $b$ is nonnegative and nonzero, there exist $c>0$ and a measurable set $\omega\subset(0,1)$ of positive measure such that $b\geq c$ a.e. on $\omega$, as can be seen by observing that \(\{b>0\}=\bigcup\limits_{n\geq1}\left\{b\geq \frac1n \right\}.\)

The free semigroup $(T(t))_{t\geq0}$, corresponding to $\mu=0$, is contractive but neither isometric nor exponentially stable. For every $\mu>0$, the damped semigroup satisfies
\[
    \norm{S_\mu(t)}\leq e^{-c_\mu t},\; t\geq0,
    \quad
    c_\mu=\min\left\{\frac12,\frac{\mu c|\omega|}{2}\right\}.
\]
Nevertheless, the free dynamics is not exactly observable through $B^{\frac12}$ on any finite time interval, where $B$ denotes multiplication by $b$.
\end{example}

\begin{proof}
Let \(Av=v''\) with domain
\[
\D(A)=\left\{v\in H^2(0,1):v'(0)=v'(1)=0\right\}.
\]
The Neumann heat semigroup \(T(t)=e^{tA}\) is contractive and fixes the constant function \(\mathds{1}\). On the other hand, for \(n\ge1\),
\[
 e_n(x)=\sqrt{2}\cos(n\pi x),\qquad
 T(t)e_n=e^{-\lambda_n t}e_n,\qquad \lambda_n=n^2\pi^2,
\]
where $e_n$ are normalized eigenfunctions of $A$. Thus \(\|T(t)\|=1\) for every \(t\ge0\), whereas
\(\|T(t)e_1\|_2<\|e_1\|_2\) for every \(t>0\).

Define \(Bv=bv\) on its maximal domain \(\D(B)=\{v\in L^2(0,1):bv\in L^2(0,1)\}\). Then $B$ is self-adjoint and nonnegative. Moreover,
$B$ is unbounded if and only if $b\notin L^\infty(0,1)$. Since \(b\in L^2(0,1)\) and \(H^1(0,1)\hookrightarrow L^\infty(0,1)\), Hölder's inequality gives
\begin{equation}\label{emb}
\|Bv\|_2\le C_b\|v\|_{H^1(0,1)},
\end{equation}
where $C_b=C\|b\|_2.$ In particular, \(\D(A)\subset \D(B)\), and \(B\) is bounded for the graph norm of \(A\). To verify Miyadera--Voigt admissibility, we use
the free energy identity
\[
 2\int_0^h\|\partial_xT(t)f\|_2^2\,\d t
 =\|f\|_2^2-\|T(h)f\|_2^2,\qquad f\in \D(A).
\]
Using \eqref{emb}, the Cauchy--Schwarz inequality and contractivity, we obtain
\[
 \int_0^h\|BT(t)f\|_2\,\d t
 \le C_b\sqrt h\left(\int_0^h\|T(t)f\|_{H^1(0,1)}^2\,\d t\right)^{\frac12}
 \le C_b\sqrt{h\left(h+\frac12\right)}\,\|f\|_2.
\]
Theorem \ref{thm0} then shows that \(A-\mu B\), with domain \(\D(A)\), generates a contraction $C_0$-semigroup \((S_\mu(t))_{t\ge 0}\) for every $\mu>0$.

The key estimate for stability is elementary. For every $v\in H^1(0,1)$ and $x,y\in(0,1)$, we have \(
    |v(x)|^2\leq 2|v(y)|^2+2\norm{v'}_2^2.\) Integrating with respect to $y\in\omega$, dividing by $|\omega|$, and then integrating with respect to $x\in(0,1)$, we obtain, since $b\geq c$ a.e. on $\omega$,
\begin{equation}\label{eq:heat-poincare}
    \norm{v}_2^2
    \leq 2\norm{v'}_2^2
    +\kappa\int_0^1 b(x)|v(x)|^2\,\d x,
    \qquad
    \kappa:=\frac{2}{c|\omega|}.
\end{equation}
Consequently, for $f\in\D(A)$ and $u(t)=S_\mu(t)f$,
\begin{align*}
    \frac12\frac{\d}{\d t}\norm{u(t)}_2^2
    &=-\norm{\partial_xu(t)}_2^2
    -\mu\int_0^1 b(x)|u(t,x)|^2\,\d x\\
    &\leq -c_\mu\norm{u(t)}_2^2.
\end{align*}
Integration and density yield the asserted exponential bound on $H$.

The same spatial inequality yields \eqref{genobs} directly. Set
\[
    d=\norm{f}_2^2-\norm{T(1)f}_2^2,
    \qquad
    \mathcal{O}=\int_0^1
    \norm{B^{\frac12}T(t)f}_2^2\,\d t.
\]
Applying \eqref{eq:heat-poincare} to $v=T(t)f$, integrating over $(0,1)$, and using contractivity and the free energy identity, we obtain
\[
    \norm{T(1)f}_2^2
    \leq\int_0^1\norm{T(t)f}_2^2\,\d t
    \leq d+\kappa\mathcal{O}.
\]
Hence,
\[
    \norm{f}_2^2
    \leq 2d+\kappa\mathcal{O}
    \leq\max\{2,\kappa\}(d+\mathcal{O}).
\]
Thus, \eqref{genobs} holds with
\[
    \tau=1,\qquad
    \delta=\min\left\{\frac12,\frac{c|\omega|}{2}\right\}.
\]

Note that here the generalized observability \eqref{genobs} holds whereas the observability \eqref{eq:observability} fails. Indeed, for every \(\tau>0\) and $n\geq 1$, the normalized eigenfunctions satisfy
\[
 \int_0^\tau\|B^{\frac12}T(t)e_n\|_2^2\,\d t
 =\frac{1-e^{-2\lambda_n\tau}}{2\lambda_n}
     \int_0^1 b(x)|e_n(x)|^2\,\d x
 \le \frac{\|b\|_{L^1(0,1)}}{\lambda_n}
 \longrightarrow 0, \; n\to \infty.
\]
Since \(\|e_n\|_2=1\), no positive observability constant can exist.
In fact, the same obstruction applies to every nonnegative
multiplication damping on $(0,1)$ with \(\D(A)\subset \D(B)\):
the inclusion \(\mathds{1}\in \D(A)\) forces \(b\in L^2(0,1)\subset L^1(0,1)\).
\end{proof}
This example illustrates the role of the free energy loss $\norm{x}^2-\norm{T(\tau)x}^2$ in \eqref{genobs}. On every fixed time interval, the observed energy of the normalized high-frequency modes tends to zero, whereas the free heat flow dissipates almost all of their initial energy. Thus Theorem~\ref{thm:main} yields exponential stability for every $\mu>0$, although exact observability fails.

For instance, consider the unbounded localized damping coefficient
\[
    b(x)=x^{-\frac14}\mathds{1}_{(0,\frac12)}(x).
\]
Taking $c=1$ and $\omega=(0,\frac12)$, we obtain $\kappa=4$, $\delta=\frac14$, and the explicit decay
estimate
\[
    \norm{S_\mu(t)}\leq e^{-c_\mu t},
    \qquad
    c_\mu=\min\left\{\frac12,\frac{\mu}{4}\right\}.
\]

In the remaining three examples, the free semigroup is isometric. By Corollary~\ref{cor:isometric}, exponential stability is therefore
equivalent to exact observability through $B^{\frac12}$.
\begin{example}[Damped transport equation]\label{ex:transport}
Consider the periodic transport equation with possibly unbounded localized damping:
\[
\begin{cases}
\partial_t u+\partial_x u+\mu b(x)u=0,
    & t>0,\quad 0<x<1,\\
u(t,0)=u(t,1),
    & t>0,\\
u(0,x)=u_0(x),
    & 0<x<1,
\end{cases}
\]
Let $0\leq b\in L^2(0,1)$, extended periodically to $\mathbb{R}$ with period $1$, and set
\[
    \beta:=\int_0^1 b(x)\,\d x.
\]
For instance, one may consider the unbounded localized damping coefficient
\[
    b(x)=|\sin(\pi x)|^{-\alpha}
    \mathds{1}_{(0,\frac12)}(x),
    \qquad 0<\alpha<\frac12,
\]
extended periodically to $\mathbb{R}$. More generally, any nonnegative measurable coefficient
satisfying
\[
    b(x)\leq C|\sin(\pi x)|^{-\alpha},
    \qquad\text{a.e. in }(0,1),
\]
for some $C>0$ and $0<\alpha<\frac12$, belongs to this class.

The associated semigroup is exponentially stable for every $\mu>0$ if and only if $\beta>0$, or equivalently, $b\not\equiv0$. Moreover, its optimal exponential decay rate is $\mu\beta$.
\end{example}

\begin{proof}
Set
\[
H=L^2(0,1),\;
Af=-f',\;
D(A)=H_{\mathrm{per}}^1(0,1)
:=\{f\in H^1(0,1):f(0)=f(1)\}.
\]
Then \(A\) generates the unitary translation group
\[
(T(t)f)(x)=\tilde{f}(x-t),
\]
where functions are extended periodically with period \(1\) ($\tilde{f}(x)=f(x-\lfloor x\rfloor)$). In particular,
\[
\|T(t)f\|_2=\|f\|_2,
\;
T(1)=I.
\]

Now define the multiplication operator
\[
Bf=bf,\;
D(B)=\{f\in L^2(0,1):bf\in L^2(0,1)\}.
\]
Since \(b\) is real-valued and nonnegative, \(B\) is self-adjoint and nonnegative. Moreover,
\[
H_{\mathrm{per}}^1(0,1)\hookrightarrow L^\infty(0,1),
\]
implies \(\D(A)\subset \D(B).\) The operator \(B\) is unbounded in general.

We verify admissibility and observability using the same identity. For every nonnegative $w\in L^1(0,1)$ and $f\in\D(A)$, periodicity and Tonelli's theorem give
\begin{align*}
    \int_0^1\int_0^1 w(x)|f(x-t)|^2\,\d x\,\d t
    &=\int_0^1 w(x)
    \left(\int_0^1|f(x-t)|^2\,\d t\right)\d x\\
    &=\norm{w}_{L^1(0,1)}\norm{f}_2^2.
\end{align*}
Taking $w=b^2$ and applying the Cauchy--Schwarz inequality, we obtain
\[
    \int_0^1\norm{BT(t)f}_2\,\d t
    \leq\left(\int_0^1\norm{BT(t)f}_2^2\,\d t
    \right)^{\frac12}
    =\norm{b}_2\norm{f}_2.
\]
Thus, \eqref{eq:admissibility} holds with $\tau_0=1$ and $K=\norm{b}_2$.

Similarly, taking $w=b$ yields
\[
    \int_0^1\norm{B^{\frac12}T(t)f}_2^2\,\d t
    =\beta\norm{f}_2^2.
\]
Consequently, \eqref{eq:observability} holds if and only if $\beta>0$, in which case we may take $\tau=1$ and $\delta=\beta$. The characterization of exponential stability then follows from Corollary~\ref{cor:isometric}.

In this example, the semigroup also has an explicit representation. The method of characteristics gives
\[
(S_\mu(t)f)(x)
=
\exp\left(-\mu\int_0^t b(x-s)\,\d s\right)f(x-t),
\]
where \(b\) and \(f\) are periodically extended. Since \(b\ge0\), this formula directly implies contractivity.

Periodicity gives
\[
\int_0^1 b(x-s)\,\d s=\beta,
\;
f(x-1)=f(x),
\]
and consequently $S_\mu(1)=e^{-\mu\beta}I.$ For \(t\ge0\), write
\[
t=n+r,\; n\in\mathbb{N}_0,\quad 0\le r<1.
\]
The semigroup property and contractivity imply
\[
\|S_\mu(t)\|
=\|S_\mu(r)S_\mu(1)^n\|
\le e^{-\mu\beta n}.
\]
Since \(n\ge t-1\), we conclude that
\[
\|S_\mu(t)\|
\le e^{\mu\beta}e^{-\mu\beta t},
\; t\ge0,\quad \mu>0.
\]
Thus exponential stability holds for every positive damping gain $\mu$ when $\beta>0$.

On the other hand, since
\[
    \norm{S_\mu(n)}=e^{-\mu\beta n},
    \qquad n\in\mathbb{N},
\]
no exponential decay rate greater than $\mu\beta$ is possible. Hence, the optimal decay rate for $\beta>0$ is given by
\[
    \gamma_*(\mu)=\mu\beta.
\]
\end{proof}
This example shows that the optimal decay rate may depend linearly on the damping gain. Moreover, since
\[
    E_1(\mu)=1-e^{-2\mu\beta}, \;\beta>0,
\]
it also establishes the sharpness of the factor $\min\{r,\frac1r\}$ in \eqref{eq:E-comparison} for $0<r<1$ (see Remark~\ref{rmk3}).

Finally, whenever $\beta>0$, the isometry of the free semigroup and Corollary~\ref{cor:infinite-admissibility} imply that $B$ is not infinite-time $L^1$-admissible.

\begin{rmk}[Damped transport on the half-line]
Consider the transport equation of Example~\ref{ex:transport} on \(L^2(0,\infty)\), with the boundary condition \(u(t,0)=0\) and with \(b\) extended \(1\)-periodically to the whole half-line. The free semigroup \((T(t))_{t\ge 0}\) is the right shift. It preserves the \(L^2\)-norm, but \(T(t)\) is not surjective for \(t>0\), since every function in its range vanishes on \((0,t)\). Thus \((T(t))_{t\ge 0}\) is isometric without extending to a group.

The same periodicity argument as in Example~\ref{ex:transport} yields admissibility in time $1$ and, whenever $\beta>0$, exact observability in the same time. The characteristic formula gives
\[
    S_\mu(1)=e^{-\mu\beta}T(1),\qquad
    \norm{S_\mu(n)}=e^{-\mu n\beta},
    \quad n\geq1.
\]
Consequently, for every $\mu>0$, exponential stability holds if and only if $\beta>0$, and the optimal decay rate is again $\mu\beta$.
\end{rmk}

\begin{example}[Damped wave equation]\label{ex:wave}
Consider the one-dimensional wave equation with possibly unbounded damping
\begin{equation}\label{eqwave}
\begin{cases}
\partial_{tt}u-\partial_{xx}u+\mu b(x)\partial_tu=0,
    & t>0,\quad 0<x<1,\\
u(t,0)=u(t,1)=0,
    & t>0,\\
u(0,x)=u_0(x),\; \partial_tu(0,x)=u_1(x),
    & 0<x<1,
\end{cases}
\end{equation}
where $0\leq b\in L^2(0,1)$. For every $\mu>0$, the associated semigroup is exponentially stable if and only if $b\not\equiv0$. No geometric condition is imposed on the support of $b$.
\end{example}

\begin{proof}
We consider the energy space
\[
H=H_0^1(0,1)\times L^2(0,1),
\;
\|(f,g)\|_H^2=\|f'\|_2^2+\|g\|_2^2.
\]
Define
\[
A\begin{pmatrix}f\\g\end{pmatrix}
=
\begin{pmatrix}g\\f''\end{pmatrix},
\;
D(A)=
\bigl(H^2(0,1)\cap H_0^1(0,1)\bigr)\times H_0^1(0,1).
\]
The operator \(A\) is skew-adjoint on \(H\), and therefore generates a unitary \(C_0\)-group \((T(t))_{t\in\mathbb R}\). In particular,
\[
\|T(t)U\|_H=\|U\|_H,
\; U\in H.
\]

Define the damping operator by
\[
B\begin{pmatrix}f\\g\end{pmatrix}
=
\begin{pmatrix}0\\bg\end{pmatrix},
\;
D(B)=H_0^1(0,1)\times
\{g\in L^2(0,1):bg\in L^2(0,1)\}.
\]
Since multiplication by the real nonnegative function \(b\) is self-adjoint on its maximal domain, $B=B^*\ge0.$ Moreover,
\[
B^{\frac{1}{2}}\begin{pmatrix}f\\g\end{pmatrix}
=
\begin{pmatrix}0\\\sqrt{b}\,g\end{pmatrix}
\]
on its natural domain.

Since $b\in L^2(0,1)$ and $H_0^1(0,1)\hookrightarrow L^\infty(0,1)$, we have
\[
    \norm{bg}_2
    \leq \norm{b}_2\norm{g}_\infty
    \leq C\norm{b}_2\norm{g'}_2,
    \qquad g\in H_0^1(0,1).
\]
Hence, $\D(A)\subset\D(B)$. Moreover, $B$ is unbounded if and only if $b\notin L^\infty(0,1)$.

We now establish the admissibility and observability estimates.
Here, we set
\[
e_n(x)=\sqrt{2}\sin(n\pi x),
\; n\ge1,
\]
and write the initial state \(U_0=(f,g)\in \D(A)\) as
\[
f=\sum_{n\ge1}f_ne_n,
\;
g=\sum_{n\ge1}g_ne_n.
\]
Set \(a_n=(n\pi)^2|f_n|^2+|g_n|^2.\) Parseval's identity gives \(\displaystyle\sum_{n\ge1}a_n=\|U_0\|_H^2.\) Write
\[
T(t)U_0=(z(t),\partial_tz(t)),
\]
where \(z\) solves the undamped Dirichlet wave equation. Its velocity has the Fourier expansion
\[
\partial_tz(t,x)
=
\sum_{n\ge1}
\bigl[-n\pi f_n\sin(n\pi t)
      +g_n\cos(n\pi t)\bigr]e_n(x).
\]
On the interval \((0,2)\), the functions
\[
\{\sin(n\pi t),\cos(n\pi t):n\ge1\}
\]
are mutually orthogonal, and each has squared \(L^2(0,2)\)-norm equal to \(1\). Consequently, for every nonnegative \(w\in L^1(0,1)\),
\begin{equation}
\label{eq:wave-weighted-identity}
\int_0^2\int_0^1
w(x)|\partial_tz(t,x)|^2\,\d x\,\d t
=
\sum_{n\ge1}a_n
\int_0^1w(x)|e_n(x)|^2\,\d x.
\end{equation}
This identity follows first for finite Fourier sums. For \(U_0\in \D(A)\), passage to the limit is justified by
convergence of the velocity sums in \(C([0,2];H_0^1(0,1))\), together with \(H_0^1(0,1)\hookrightarrow L^\infty(0,1)\).

Taking $w=b^2$ in \eqref{eq:wave-weighted-identity} and using $|e_n(x)|^2\leq2$, we obtain
\begin{align*}
    \int_0^2\norm{BT(t)U_0}_H^2\,\d t
    &=\sum_{n\geq1}a_n
    \int_0^1 b(x)^2|e_n(x)|^2\,\d x\\
    &\leq 2\norm{b}_2^2\sum_{n\geq1}a_n\\
    &=2\norm{b}_2^2\norm{U_0}_H^2.
\end{align*}
The Cauchy--Schwarz inequality therefore yields
\[
    \int_0^2\norm{BT(t)U_0}_H\,\d t
    \leq\sqrt{2}
    \left(\int_0^2\norm{BT(t)U_0}_H^2\,\d t
    \right)^{\frac12}
    \leq 2\norm{b}_2\norm{U_0}_H.
\]
Thus, the Miyadera--Voigt admissibility estimate \eqref{eq:admissibility} holds with $\tau_0=2$ and $K=2\norm{b}_2$.

To establish observability, take $w=b$ in \eqref{eq:wave-weighted-identity}. We obtain
\begin{align*}
    \int_0^2\norm{B^{\frac12}T(t)U_0}_H^2\,\d t
    &=\sum_{n\geq1}a_n
    \int_0^1 b(x)|e_n(x)|^2\,\d x\\
    &\geq \delta_b\sum_{n\geq1}a_n\\
    &=\delta_b\norm{U_0}_H^2,
\end{align*}
where
\[
    \delta_b:=\inf_{n\geq1}
    \int_0^1 b(x)|e_n(x)|^2\,\d x.
\]
In fact, $\delta_b$ is the best constant in \eqref{eq:observability} at time $\tau=2$, as is seen by taking $U_0=(0,e_n)$.

Assume that $b\not\equiv0$. Since $b\geq0$ and each $e_n$ vanishes only at finitely many points of $(0,1)$, we have
\[
    \int_0^1 b(x)|e_n(x)|^2\,\d x>0,
    \qquad n\geq1.
\]
Moreover, by the Riemann--Lebesgue lemma,
\begin{align*}
    \int_0^1 b(x)|e_n(x)|^2\,\d x
    &=\int_0^1 b(x)\,\d x
    -\int_0^1 b(x)\cos(2n\pi x)\,\d x\\
    &\longrightarrow \int_0^1 b(x)\,\d x>0
    \qquad\text{as }n\to\infty.
\end{align*}
Since a sequence of positive numbers converging to a positive limit has a positive infimum, we conclude that $\delta_b>0$.

Thus, \eqref{eq:observability} holds with $\tau=2$ and $\delta=\delta_b>0$. Conversely, if $b\equiv0$, the damped semigroup
coincides with the unitary free semigroup and is therefore not exponentially stable.

Consequently, by Corollary~\ref{cor:isometric}, whenever $b\not\equiv0$, the operator
\[
    G_\mu=A-\mu B,\qquad \D(G_\mu)=\D(A),
\]
generates an exponentially stable contraction semigroup $(S_\mu(t))_{t\geq0}$ on $H$ for every $\mu>0$.

Equivalently, there exist constants \(M_\mu\ge1\) and \(\gamma_\mu>0\) such that the energy
\[
\mathcal{E}_\mu(t)
=
\frac12\left(
\|\partial_xu(t)\|_2^2+\|\partial_tu(t)\|_2^2
\right)
\]
satisfies
\[
\mathcal{E}_\mu(t)
\le M_\mu^2e^{-2\gamma_\mu t}\mathcal{E}_\mu(0),
\; t\ge0.
\]
\end{proof}
To illustrate how to obtain explicit constants, let $I=(0,\frac12)$ and suppose that, for some
$0<c\leq M$ and $0<\alpha<\frac12$,
\[
    c\mathds{1}_I(x)\leq b(x)
    \leq M(2x)^{-\alpha}\mathds{1}_I(x)
    \qquad\text{for a.e. }x\in(0,1).
\]
Since
\[
    \norm{b}_2^2\leq\frac{M^2}{2(1-2\alpha)}
    \quad\text{and}\quad
    \int_0^1 b(x)|e_n(x)|^2\,\d x
    \geq c\int_0^{\frac12}|e_n(x)|^2\,\d x
    =\frac c2,
\]
we may take
\[
    \tau_0=\tau=2,\qquad
    K=M\sqrt{\frac{2}{1-2\alpha}},
    \qquad \delta=\frac c2.
\]
In particular, $K=2$ and $\delta=\frac12$ are valid whenever
\[
    \mathds{1}_I(x)\leq b(x)
    \leq (2x)^{-\frac14}\mathds{1}_I(x).
\]
This includes the unbounded coefficient $b(x)=(2x)^{-\frac14}\mathds{1}_I(x)$. The lower bound on $I$ is used only to obtain an
explicit value of $\delta$.

Neither the bounded-damping criterion of \cite{Har89} nor the decay-rate analysis of \cite{CZ94} directly covers this unbounded coefficient, while the small-gain results of \cite{Ouz17,Ou} guarantee exponential stability only for sufficiently small positive gains. The gain can nevertheless affect the decay rate. Remark~\ref{rmk3} shows that, for the same equation with $b\equiv1$, the optimal decay rate is of order $\frac1\mu$ as $\mu\to\infty$. Thus the order allowed by Proposition~\ref{prop:gains} is attained.

Our argument uses \eqref{eq:wave-weighted-identity} directly, without imposing the transfer-function condition of \cite[Theorem 2.2]{Amm1}. 

\begin{rmk}
In Examples~\ref{ex:neumann-heat-local-damping}--\ref{ex:wave}, let $b=p\mathds{1}_\omega$, where $0\leq p\in L^2(0,1)$ and $\omega\subset(0,1)$ is measurable. Exponential stability holds for every $\mu>0$ precisely when $$|\omega\cap\{p>0\}|>0.$$ In particular, if $p>0$ almost everywhere, any set of positive measure suffices. The choice $\omega=(0,\frac12)$ above simplifies the computation of the observability constant.
\end{rmk}
The next example illustrates a different way of verifying the hypotheses of Corollary~\ref{cor:isometric} for the wave equation. For Example~\ref{ex:wave}, the Fourier identity \eqref{eq:wave-weighted-identity} gives both admissibility and observability on $(0,2)$. In Example~\ref{ex:dwave}, a local energy estimate controls the damping singularity on $(0,\frac1{16})$, while a multiplier estimate yields observability from a boundary layer for every $\tau>2$. Thus, the two hypotheses can be verified by different methods and on different time intervals.

\begin{example}[Multidimensional wave equation]\label{ex:dwave}
Consider the Dirichlet wave equation on the unit ball with unbounded localized damping.

Let \(d\ge 2\), and set
\[
\Omega=\{x\in\mathbb R^d:|x|<1\},
\qquad
\omega=\left\{x\in\Omega:|x|>\frac{1}{2}\right\}.
\]
Let $a=(\frac{3}{4},0,\ldots,0)\in \omega$ and consider the damping coefficient
\begin{equation}\label{ex3:b}
 b(x)=\mathds1_\omega(x) |x-a|^{-\frac{1}{4}},
 \qquad x\in\Omega\setminus\{a\}.
\end{equation}
This coefficient is nonnegative, unbounded near the interior point \(a\in\omega\), and vanishes on \(\Omega\setminus\omega\).

For \(\mu>0\), consider the damped wave equation
\begin{equation}\label{ex3:pde}
 \begin{cases}
 u_{tt}-\Delta u+\mu b(x)u_t=0,
       &t>0,\ x\in\Omega,\\
 u=0, &t>0,\ x\in\partial\Omega,\\
 u(0,x)=f(x),\quad u_t(0,x)=g(x), &x\in\Omega.
 \end{cases}
\end{equation}
The hypotheses of Corollary~\ref{cor:isometric} are satisfied on the energy space $$H=H_0^1(\Omega)\times L^2(\Omega),$$ and the free
dynamics is exactly observable through $B^{\frac12}$. Consequently, the associated semigroup is exponentially stable for every $\mu > 0$.
\end{example}

\begin{proof}
Equip \(H\) with the energy norm
\[
 \norm{(f,g)}_H^2
 =\norm{\nabla f}_{L^2(\Omega)}^2+\norm{g}_{L^2(\Omega)}^2.
\]

Define the conservative wave operator by
\[
A\begin{pmatrix}f\\g\end{pmatrix}
=
\begin{pmatrix}g\\\Delta f\end{pmatrix},
\qquad
D(A)
=
\bigl(H^2(\Omega)\cap H_0^1(\Omega)\bigr)
\times H_0^1(\Omega).
\]
The operator \(A\) is skew-adjoint on \(H\), and therefore generates a unitary \(C_0\)-group \((T(t))_{t\in\mathbb R}\). Writing
\[
 T(t)U_0=(z(t),z_t(t)),\qquad U_0=(f,g),
\]
the function \(z\) solves the conservative wave equation, and
\begin{equation}\label{ex3:energy}
 \norm{\nabla z(t)}_2^2+\norm{z_t(t)}_2^2=\norm{U_0}_H^2,
 \qquad t\in\mathbb{R}.
\end{equation}

Define the damping operator by
\[
B\begin{pmatrix}f\\g\end{pmatrix}
=
\begin{pmatrix}0\\bg\end{pmatrix},
\qquad \D(B)=H_0^1(\Omega)\times
       \left\{g\in L^2(\Omega):bg\in L^2(\Omega)\right\}.
\]
Since $b\ge 0$, \(B=B^*\ge0\), and
\[
B^{\frac{1}{2}}\begin{pmatrix}f\\g\end{pmatrix}
=
\begin{pmatrix}0\\b^{\frac{1}{2}}g\end{pmatrix}
\]
on its natural domain.

Since $|x-a|^{-\frac{d}2}$ is locally integrable in $\mathbb R^d$, we have $b\in L^{2d}(\Omega)$. The Sobolev embedding $H_0^1(\Omega)\hookrightarrow L^{\frac{2d}{d-1}}(\Omega)$ and H\"older's inequality give
\[
  \|bg\|_2
  \leq \|b\|_{2d}\|g\|_{\frac{2d}{d-1}}
  \leq C\|b\|_{2d}\|\nabla g\|_2,\qquad g\in H_0^1(\Omega).
\]
Hence $\mathcal D(A)\subset\mathcal D(B)$.
\medskip

\noindent\emph{Admissibility of the unbounded damping.}
Fix \(U_0=(f,g)\in \D(A)\), and let \(z\) be the solution of the conservative wave defined above. Extend \(f,g\) by zero outside
\(\Omega\), and denote these extensions by \(\widetilde f,\widetilde g\).
Since \(f\in H_0^1(\Omega)\),
\[
 \widetilde f\in H^1(\mathbb{R}^d),\qquad
 \norm{\nabla\widetilde f}_{L^2(\mathbb{R}^d)}^2
 +\norm{\widetilde g}_{L^2(\mathbb{R}^d)}^2=\norm{U_0}_H^2.
\]
Let $Z$ solve the free wave equation on $\mathbb R^d$, with initial data $(\widetilde f,\widetilde g)\in H^1(\mathbb R^d)\times L^2(\mathbb R^d)$. The local energy estimate (see, e.g., \cite[Section~1, p.~1186]{MetcalfeTataru2012}) yields
\begin{equation}\label{ex3:local-energy}
 \int_{\mathbb R}\int_{B(a,r)} |Z_t(t,x)|^2\,\d x\,\d t
 \le C r
 \left(
   \|\nabla\widetilde f\|_{L^2(\mathbb R^d)}^2
   +\|\widetilde g\|_{L^2(\mathbb R^d)}^2
 \right),
 \; a\in\mathbb R^d,\; r>0,
\end{equation}
where $C$ depends only on the dimension.

Now, choosing $ R=\frac18$ and $h=\frac1{16}$, the inequality $|a|+R+h=\frac{15}{16}<1$ ensures that \(\overline{B(a,R+h)}\subset\Omega\). Finite propagation speed therefore gives
\[
 Z=z,\qquad Z_t=z_t
 \quad\text{a.e. on }(0,h)\times B(a,R).
\]
See \cite[\S2.4.3, Theorem~6]{Evans2010}; the domain-of-dependence property extends to energy solutions by approximation.

Consequently, \eqref{ex3:local-energy} gives
\begin{equation}\label{ex3:F}
 F(r):=\int_0^h\int_{B(a,r)}|z_t(t,x)|^2\d x\d t
 \le Cr\norm{U_0}_H^2,
 \qquad 0<r\le R.
\end{equation}

For \(0<s<R\), the identity
\[
 s^{-\frac{1}{2}}=R^{-\frac{1}{2}}
       +\frac12\int_s^R r^{-\frac{3}{2}}\d r
\]
and Tonelli's theorem imply
\begin{align}
 &\int_0^h\int_{B(a,R)}
       |x-a|^{-\frac{1}{2}}|z_t(t,x)|^2\d x\d t
       \notag\\
 &\qquad=R^{-\frac{1}{2}}F(R)
       +\frac12\int_0^R r^{-\frac{3}{2}}F(r)\d r
       \notag\\
 &\qquad\le C
       \left(\sqrt R+\frac12\int_0^R r^{-\frac{1}{2}}\d r\right)
       \norm{U_0}_H^2
       \notag\\
 &\qquad=2C\sqrt R\,\norm{U_0}_H^2.
 \label{ex3:weighted}
\end{align}
Now
\[
 b(x)^2\le
 |x-a|^{-\frac{1}{2}}\mathds{1}_{B(a,R)}(x)+R^{-\frac{1}{2}},
 \qquad\text{for a.e. }x\in\Omega.
\]
Thus \eqref{ex3:energy} and \eqref{ex3:weighted} yield
\begin{equation}\label{ex3:L2-admissibility}
 \int_0^h\norm{BT(t)U_0}_H^2\d t
 \le C_0\norm{U_0}_H^2,
 \qquad
 C_0=2C\sqrt R+hR^{-\frac{1}{2}}.
\end{equation}
By Cauchy--Schwarz,
\begin{equation}\label{ex3:L1-admissibility}
 \int_0^h\norm{BT(t)U_0}_H\d t
 \le\sqrt{hC_0}\,\norm{U_0}_H,
 \qquad U_0\in \D(A).
\end{equation}
This is the Miyadera--Voigt admissibility hypothesis, with \(\tau_0=h\) and \(K=\sqrt{hC_0}\). Only one positive admissibility time is required.

\medskip
\noindent\emph{Observability.}
For almost every \(x\in\omega\), we have
\[
 b(x)\ge b_*,
 \qquad b_*=\left(\frac47\right)^{\frac{1}{4}}>0.
\]
The set \(\omega\) is an interior neighborhood of the whole boundary of the unit ball. The classical multiplier observability estimate
therefore gives, for every \(\tau>2\), a constant \(c_\tau>0\) such that
\begin{equation}\label{ex3:bounded-observation}
 \int_0^\tau\int_\omega|z_t(t,x)|^2\d x\d t
 \ge c_\tau\norm{U_0}_H^2.
\end{equation}
More precisely, take the multiplier center \(x^0=0\) in the proof of \cite[Theorem 3.1]{Zu24}. Then \(\Gamma(x^0)=\partial\Omega\), \(R(x^0)=1\), and the sufficient time condition is \(\tau>2R(x^0)=2\). It follows that
\begin{align}
 \int_0^\tau\norm{B^{\frac{1}{2}}T(t)U_0}_H^2\d t
 &=\int_0^\tau\int_\Omega b(x)|z_t(t,x)|^2\d x\d t
       \notag\\
 &\ge b_*\int_0^\tau\int_\omega|z_t(t,x)|^2\d x\d t
       \notag\\
 &\ge b_*c_\tau\norm{U_0}_H^2,
 \qquad U_0\in \D(A).
 \label{ex3:observation}
\end{align}
Then, for every \(\mu>0\), the operator
\[
G_\mu=A-\mu B,
\qquad \D(G_\mu)=\D(A),
\]
generates an exponentially stable contraction semigroup \((S_\mu(t))_{t\ge0}\) on \(H\). Thus there exist
\(M_\mu\ge1\) and \(\gamma_\mu>0\) such that
\[
\|S_\mu(t)\|_{\mathcal L(H)}
\le M_\mu e^{-\gamma_\mu t},
\qquad t\ge0.
\]
Since
\[
S_\mu(t)(f,g)=(u(t),u_t(t)),
\]
the wave energy
\[
\mathcal{E}_\mu(t)
=
\frac12\int_\Omega
\left(
|\nabla u(t,x)|^2+|u_t(t,x)|^2
\right)\,\d x
\]
satisfies
\[
\mathcal{E}_\mu(t)
\le
M_\mu^2e^{-2\gamma_\mu t}\mathcal{E}_\mu(0),
\qquad t\ge0.
\]
\end{proof}

\begin{rmk}
The same conclusion holds if, for some \(b_*,M>0\) and \(0<\alpha<\frac12\),
\[
 b_*\mathds1_\omega(x)\le b(x)
 \le M\mathds1_\omega(x)|x-a|^{-\alpha}
 \qquad\text{for a.e. }x\in\Omega .
\]
\end{rmk}

\section{Concluding remarks}\label{sec:concl}

Theorem~\ref{thm:main} characterizes exponential stability for
contraction semigroups by the generalized observability estimate
\eqref{genobs}. The Neumann heat equation shows that the energy
dissipated by the free dynamics cannot in general be omitted.
For an isometric semigroup, this term vanishes, and
Corollary~\ref{cor:isometric} identifies exact observability through
$B^{\frac12}$ as the necessary and sufficient condition.

The quantitative comparison in Proposition~\ref{prop:gains} shows
that exponential stability is independent of the positive gain.
The optimal decay rate, however, grows linearly with the gain for
periodic transport with nonzero damping and is of order $\frac1\mu$
for the uniformly damped string as $\mu\to\infty$.

The finite-time admissibility assumption is essential for these
applications: in each example with nonzero damping, the damped
semigroup is exponentially stable while the free semigroup is not.
Hence $B$ cannot be infinite-time $L^1$-admissible for the free
semigroup, by the characterization of infinite-time admissibility
in Section~3.

We propose two directions for further study:
\begin{enumerate}[label=\textup{(\arabic*)}]
\item \emph{Decay for large gains.} For fixed $\nu,\tau>0$ with $E_\tau(\nu)>0$, \eqref{eq:E-comparison} gives $E_\tau(\mu)\geq\nu \frac{E_\tau(\nu)}\mu$
for $\mu\geq\nu$. This yields a lower bound of order $\frac1\mu$ for the optimal decay rate as $\mu\to\infty$.

Assuming exponential stability for one positive gain, what additional conditions on the pair $(A,B)$ ensure that $\gamma_*(\mu) \le \frac C\mu \quad \forall \mu \ge \mu_0$ for some constants $C>0$ and $\mu_0>0$?



\item \emph{Boundary damping.} When damping acts on the boundary, the domain of the generator $G_\mu$ may depend on the gain $\mu$, so that the common-domain argument used in Proposition~\ref{prop:gains} no longer applies directly. Suppose that, for each $\mu>0$, $G_\mu$ generates a contraction semigroup $(S_\mu(t))_{t\geq0}$ on a fixed energy space $H$. Under what conditions on the boundary feedback does
the energy-loss estimate \eqref{eq0:E-comparison} remain valid for all $\mu,\nu>0$ and $\tau>0$?
\end{enumerate}

\section*{Use of AI tools}
AI tools were used to assist with language editing, mathematical review, and the presentation of selected proofs. The authors take full responsibility for all mathematical results, references, and the final version of the manuscript.

\end{document}